\PassOptionsToPackage{unicode}{hyperref}
\PassOptionsToPackage{hyphens}{url}
\documentclass[
  11pt,
]{amsart}
\usepackage{amsmath,amssymb}
\usepackage{iftex}
\ifPDFTeX
  \usepackage[T1]{fontenc}
  \usepackage[utf8]{inputenc}
  \usepackage{textcomp} 
\else 
  \usepackage{unicode-math} 
  \defaultfontfeatures{Scale=MatchLowercase}
  \defaultfontfeatures[\rmfamily]{Ligatures=TeX,Scale=1}
\fi
\usepackage{lmodern}
\ifPDFTeX\else
\fi
\IfFileExists{upquote.sty}{\usepackage{upquote}}{}
\IfFileExists{microtype.sty}{
  \usepackage[]{microtype}
  \UseMicrotypeSet[protrusion]{basicmath} 
}{}
\makeatletter
\@ifundefined{KOMAClassName}{
  \IfFileExists{parskip.sty}{%
    \usepackage{parskip}
  }{
    \setlength{\parindent}{0pt}
    \setlength{\parskip}{6pt plus 2pt minus 1pt}}
}{
  \KOMAoptions{parskip=half}}
\makeatother
\usepackage{xcolor}
\usepackage[margin=1.12in]{geometry}
\providecommand{\tightlist}{%
  \setlength{\itemsep}{0pt}\setlength{\parskip}{0pt}}
\ifLuaTeX
  \usepackage{selnolig}  
\fi
\usepackage{bookmark}
\IfFileExists{xurl.sty}{\usepackage{xurl}}{} 
\hypersetup{
  pdftitle={An ETCS Foundation for Large Sets over New Foundations with Urelements},
  pdfauthor={Zuhair Al-Johar},
  pdfkeywords={New Foundations with urelements, relative consistency,
elementary topos, ETCS, stratified comprehension, Lean},
  hidelinks,
  pdfcreator={LaTeX via pandoc}}

\title[An ETCS foundation for large sets]{An ETCS Foundation for Large Sets over New Foundations with
Urelements}
\author{Zuhair Al-Johar}
\thanks{University of Baghdad.}
\subjclass[2020]{03E70, 03C30, 18B25, 03B35}
\keywords{New Foundations with urelements, relative consistency, elementary topos, ETCS, stratified comprehension, Lean}
\date{December 4, 2026}

\begin{document}
\begin{abstract}
Relative to the consistency of Zermelo--Fraenkel set theory with Choice
(ZFC), we construct an expansion of New Foundations with urelements
(NFU) whose category of coded set-functions is a model of Lawvere's
Elementary Theory of the Category of Sets (ETCS) with Choice. Every
ambient set of sets is an object of this category, including the set of
all ambient sets. In every model of the expansion axioms the coded
category is a nondegenerate elementary topos, and for each object there
is an object admitting no monomorphism into it. The category satisfies
ETCS with Choice whenever ambient splitting Choice holds. In the
constructed model this principle follows from Choice in the source ZFC
model. The same expansion witnesses consistency of the extended NFU
theory in a finite signed-tableau calculus. We give the construction
formalized in Lean and document its verification.
\end{abstract}
\maketitle

\section{Introduction}\label{introduction}

New Foundations with urelements (NFU) admits a set of all objects
because the formula \(x=x\) satisfies the syntactic restriction on
comprehension. That restriction, called stratification, requires a
formal assignment of levels to variables. It obstructs some familiar
graph definitions, such as the usual test for evaluation of a function
considered as an element of a set of function graphs. We ask whether an
expansion of NFU can retain its universal set while supporting ordinary
categorical universal properties for a class of large sets. Jensen
{[}7{]} established the relative consistency of NFU. We use primitive
type-level pairing, which places a pair and its two arguments at one
common level.

Our expansion adds a relation \(F\) coding certain objects by objects
with no members. Its restrictions to the sets of interest have set
graphs. A second axiom provides names for subsets and an incidence
relation that can be used in stratified graph definitions. The objects
include the set of all sets, and their arrows correspond bijectively to
the ordinary NFU set graphs between those sets. The background documents
{[}1, 2{]} motivate the axioms and discuss their foundational
implications. The model construction below uses the closed-set argument
of the combined Lean development {[}3{]}.

An elementary topos has finite limits, exponentials and a subobject
classifier. A monomorphism is an arrow cancellable on the left, and an
epimorphism is cancellable on the right. A section of \(f:A\to B\) is a
map \(r:B\to A\) with \(fr=1_B\). Nondegeneracy means the initial and
terminal objects are nonisomorphic. We use the categorical formulation
of Lawvere's Elementary Theory of the Category of Sets (ETCS) with
Choice {[}8{]} as a nondegenerate elementary topos with a terminal
generator, a natural numbers object and a section for every epimorphism.
A terminal generator means that maps from the terminal object
distinguish parallel arrows. The natural numbers object is specified by
the recursion property in §5.2. We also verify Boolean subobjects
explicitly in §5.1.

\textbf{Theorem 1.} Let \(T\) be the theory of §2, and write
\(\operatorname{Con}_{\rm tab}\) for absence of a finite refutation in
the calculus of §6.

\begin{enumerate}
\def\labelenumi{\arabic{enumi}.}
\tightlist
\item
  In every model of \(T\), the coded category is a nondegenerate
  elementary topos. It contains every set of sets and the set of all
  sets. For each object \(A\) there is an object admitting no
  monomorphism into \(A\). Neither the domain of \(F\) nor its subclass
  of objects with no members is represented by a set.
\item
  If \(\operatorname{Con}_{\rm tab}(\mathrm{ZFC})\) holds, then
  \(\operatorname{Con}_{\rm tab}(T)\) holds. A single model of \(T\)
  satisfies part 1 and has a coded category with a natural numbers
  object, Boolean subobjects, a terminal generator and a section for
  every epimorphism.
\item
  In any model of \(T\), the four additional properties in part 2 hold
  together if and only if every surjective NFU set-function between NFU
  sets has a section given by an NFU set-function.
\end{enumerate}

\textbf{Corollary (ETCS on large NFU sets).} If
\(\operatorname{Con}_{\rm tab}(\mathrm{ZFC})\) holds, there exists a
model of the extension \(T\) of NFU whose coded category is a model of
Lawvere's ETCS with Choice and in which every ambient set of sets,
including the set of all ambient sets, is an object of that category.

Theorem 1(2) gives all the required properties in a single expansion.
More generally, the coded category of every model of \(T\) with ambient
splitting Choice is a model of ETCS with Choice by Theorem 1(1) and (3).
Ambient splitting Choice is the requirement that every surjective NFU
set-function between ambient sets has an NFU set-function section. The
base axioms already give a nondegenerate elementary topos with a
terminal generator, Boolean subobjects and a natural numbers object.

\section{Axioms and graph
coordinates}\label{axioms-and-graph-coordinates}

The language has equality, membership \(\in\), a unary predicate
\(\mathrm{Set}\), a binary pair term \(p\), and a binary relation \(F\).
The universe is nonempty. Membership implies sethood of the right
argument. Extensionality applies to sets, and equality of pairs implies
equality in both coordinates. Write \(\mathrm{Empty}(a)\) for
\(\forall x\,x\notin a\). This condition includes the empty set and all
urelements. Empty pairing asserts that \(p(a,b)\) has no members
whenever both arguments have none.

In the language omitting \(F\), a stratification assigns integer levels
to variable names. Bound names may first be renamed to avoid collisions.
In a pair term both arguments and the result have the same level.
Equality matches levels and membership raises the level by one from left
to right. Sethood takes a well-typed term at any level. The logical
constructors impose no further constraints. Comprehension gives a set
\(\{x:\varphi(x,\vec u)\}\) for every stratified formula and all
parameter values. The basic logical syntax is falsity, implication and
universal quantification, with the usual classical abbreviations.

Write \(D=\{x:\exists y\,F(x,y)\}\) as an external class. An object is a
set whose members all lie in \(D\).

\begin{itemize}
\tightlist
\item
  \textbf{F1.} If \(F(x,u)\) and \(F(y,v)\), then \(x=y\) if and only if
  \(u=v\). Thus \(F\) is a partial function with injective values.
  Denote its value on \(x\in D\) by \(c(x)\).
\item
  \textbf{F2.} Every \(c(x)\) has no members.
\item
  \textbf{F3.} Every set lies in \(D\).
\item
  \textbf{F4.} If \(x,y\in D\), then \(p(c(x),c(y))\in D\).
\end{itemize}

The \textbf{local function axiom (LF)} gives, for each object \(A\), a
set \(L_A\) whose members are exactly the \(p(x,c(x))\) with \(x\in A\).
The \textbf{power representation axiom (PR)} gives, for each object
\(A\), an object \(E\) and a set \(R\). Each member of \(R\) is
\(p(e,a)\) with \(e\in E\) and \(a\in A\). For each set \(I\subseteq A\)
there is exactly one \(e\in E\) such that \[
\forall a\in A\quad (a\in I\ \longleftrightarrow\ p(e,a)\in R).
\] Conversely, each \(e\in E\) determines such a set-subset by
stratified comprehension from \(R\). The names in \(E\) and the
set-subsets of \(A\) thus correspond bijectively in the metatheory.

An ordinary graph of a function \(A\to B\) is an NFU set whose entries
are pairs \(p(a,b)\) with \(a\in A\), \(b\in B\), with exactly one such
\(b\) for each \(a\). A coded graph has entries \(p(c(a),c(b))\) subject
to the same totality and uniqueness on decoded arguments. LF gives both
changes of coordinates. For example, decode \(g\) by forming the graph
with edge test \[
\exists u\,v\,[p(a,u)\in L_A\land p(b,v)\in L_B\land p(u,v)\in g].
\] Conversely use the ordinary graph and existentially quantify over
\(a,b\) in the same local coding tests. The edge variables have a common
level and graph parameters one higher. F1 and Extensionality give
inverse unique graph assignments. Identities and compositions on
ordinary graphs come from equality and relational composition by
stratified comprehension. Their encodings give the corresponding coded
operations. The category laws follow from the relation laws and equality
of graphs with the same edges. Hence the coded category is identified,
on the same objects, with the full subcategory of NFU sets and ordinary
set-functions on the specified objects. We use ordinary graphs in the
arguments below.

\section{The topos and its size}\label{the-topos-and-its-size}

The empty set is initial and the singleton of the empty set is terminal.
In general every singleton of an element of \(D\) is an object, and each
such singleton is terminal. Objects are closed under taking set-subsets.
Thus the equalizer of two maps \(A\to B\) is the inclusion of the subset
on which their graphs agree. Restricting an equalizing graph to that
codomain gives its unique factorization.

The product of \(A,B\) is the set \(P\) of all \(p(c(a),c(b))\) with
\(a\in A\), \(b\in B\). Comprehension uses \(L_A,L_B\) and F4 makes
\(P\) an object. The projections are graphs formed using the same local
coding tests. For maps \(h:X\to A\), \(k:X\to B\), the pairing sends
\(x\) to \(w\) exactly when there are \(a,b,u,v\) with \[
\begin{gathered}
p(x,a)\in h,\quad p(x,b)\in k,\quad p(a,u)\in L_A,\\
p(b,v)\in L_B,\qquad w=p(u,v).
\end{gathered}
\] All edge variables share one level. Functionality and pair
injectivity give the unique map with these projections. Products,
equalizers and the terminal object give finite limits.

Apply PR to the product \(P\) of \(A,B\). Restrict its naming object
\(E\) to names whose incidence rows decode, via the projections of
\(P\), to total single-valued relations \(A\to B\). Write \(B^A\) for
the restricted object. The tests for totality and functionality are
stratified. For evaluation on the product of \(B^A\) and \(A\), use the
projections to obtain the input name \(e\) and element \(a\). The output
is \(b\) if there is \(w\in P\) projecting to \(a,b\) with
\(p(e,w)\in R\). For a map from the product of \(X,A\) into \(B\), hold
\(x\in X\) fixed and form the set of \(w\in P\) belonging to its induced
function at \(x\). PR gives the unique name. The transposed graph tests
agreement on every \(w\) between incidence and the given map at \(x\).
These are all graph tests with edge variables at one level and graphs
one higher. Evaluation and the uniqueness of the transposed map follow
from agreement on each row and uniqueness in PR. The same row
construction classifies subobjects of the product of \(X\) and \(A\) by
maps \(X\to E\), so PR provides categorical power objects.

Singleton points detect failure of injectivity. Thus monomorphisms are
exactly the injective graphs. Comprehension gives their images, and
reversal of the graph gives the inverse onto the image. A subobject of
\(A\), meaning a monomorphism into \(A\) up to isomorphism over \(A\),
is therefore represented by an inclusion of a set-subset. Form the
two-element object from the empty set and its singleton, and designate
one point as true. The characteristic graph of any subset is the only
arrow to this two-element object whose pullback of true represents the
subset. Existence uses comprehension with membership and its negation,
and the universal property follows by factoring graphs through the
inclusion. The empty object and a singleton are nonisomorphic, proving
nondegeneracy. A subobject of the product of \(X\) and \(A\) is
represented by a subset of the product. Its slices along the projections
are subsets of \(A\). PR on \(A\) supplies the unique name for each
slice, and the assignment of names is again a stratified graph by
agreement against the two projections and incidence. This represents
subobjects of the product by maps \(X\to E\), which is the defining
property of a categorical power object.

The set \(S_{\rm all}=\{x:\mathrm{Set}(x)\}\) exists by comprehension
and is an object by F3. Every set of sets is an object by the same
axiom. Fix an object \(A\) and its PR witnesses \(E,R\). If \(m:E\to A\)
were monic, its ordinary graph would define the stratified subset \[
I=\{a\in A:\exists e\,(p(e,a)\in m\land p(e,a)\notin R)\}.
\] Let \(e\) name \(I\) and put \(a=m(e)\). Injectivity gives \(a\in I\)
exactly when \(p(e,a)\notin R\). The incidence row named by \(e\) gives
the opposite equivalence. So \(E\) admits no monomorphism into \(A\). A
set representing \(D\) would be an object receiving all the inclusions.
A set representing the empty elements of \(D\) would give a
representation of \(D\) by its union with \(S_{\rm all}\), since every
non-set has no members. This union is given by a stratified disjunction.
Theorem 1(1) follows.

\section{Constructing the model}\label{constructing-the-model}

\subsection{A closed-set chain with an
automorphism}\label{a-closed-set-chain-with-an-automorphism}

Write \(\in_M\) for membership in a model \(M\) of ZFC, and \(X^M\) for
the external collection of members of an internal set \(X\). A
\emph{closed set} here is an internally transitive set containing the
unordered pair of any two members and the powerset of each member. For
any internal transitive set \(X\), iterate the internal powerset
operation starting at \(X\) along the full internal \(\omega^M\).
Definable finite recursion constructs the stages and Replacement
collects them. They are transitive and increasing by internal induction.
The union of their range is closed and contains \(X\) as a member. In
fact each pair of members of a stage belongs to the next stage, and each
powerset of a member belongs to the stage after that. The base \(X\)
itself belongs to its first powerset.

Starting with a model of ZFC, construct a model \(M\) with an
integer-indexed chain \(d_i\) of closed sets with \(d_i\in_M d_j\) for
\(i<j\). Obtain a membership automorphism \(j\) sending \(d_i\) to
\(d_{i-2}\), and a fixed marker \(c\in_M\omega^M\) unequal to every
externally standard numeral. Here is the model-theoretic argument. Use
Skolem functions choosing witnesses for existential formulas of the pure
membership language. Require the closed-set chain, the marker exclusions
and invariance of all atomic equalities and memberships between Skolem
terms under every integer shift of the \(d_i\), fixing the marker and
numeral constants.

For a finite fragment, choose a marker avoiding the prohibited numerals
and interpret the Skolem functions in the starting model. Repeatedly
apply the closed-set construction beginning at internal \(\omega\) to
make an external infinite seed chain. Each atomic test of two terms is a
two-coloring on increasing tuples from the seed chain. The tuple
positions correspond to the finitely many labels occurring in the terms.
Repeated applications of infinite Ramsey to the finitely many colorings
give a common infinite homogeneous subsequence. Assign all finitely many
labels needed, including the shifted ones, to that subsequence in order.
Shifting preserves the order in each tuple, so all required atomic
invariances follow. The Lean proof encodes the tuple tests in a common
finite window.

Take an ultrapower indexed by finite fragments, using an ultrafilter
extending the filter generated by fragments containing each specified
requirement. This filter is proper because a finite list of requirements
is contained in their union. In each coordinate interpret the constants
using a realization of that finite fragment. Łoś's induction gives the
tests in the ultrapower. The Skolem term hull is elementary by the
witness property and satisfies ZFC. On the hull the shift is well
defined by atomic equality invariance, preserves membership by atomic
membership invariance and has the opposite shift as inverse. This yields
the stated \(j,c\) and coherent integer powers of \(j\). Let \[
U=d_0,\qquad B=d_{-1},\qquad C=j(U)=d_{-2}.
\] Then \(C\in_M B\in_M U\). This construction uses an arbitrary
starting model and applies without external well-foundedness.

\subsection{Sethood, membership and
comprehension}\label{sethood-membership-and-comprehension}

On the external carrier \(U^M\), put \(S=\mathcal P^M(C)\) and define \[
\mathrm{Set}_N(a)\ \longleftrightarrow\ a\in_M S,\qquad
x\in_N a\ \longleftrightarrow\ a\in_M S\land j(x)\in_M a .
\] Thus \(a\) represents the exact internal subset \(j^{-1}(a)\) of
\(U\), and an internal subset \(X\) of \(U\) is represented by \(j(X)\).
By closure \(S\in_M B\), and by transitivity its members lie in \(U^M\).
The representation verifies Extensionality.

For internal Kuratowski pairing \(\langle\ ,\ \rangle_M\), let \[
\tau(x)=\langle C,x\rangle_M,\qquad
p_N(x,y)=\tau(\langle x,y\rangle_M).
\] Closure ensures these values lie in the carrier. The tag always
contains the internal singleton of \(C\). If the tag were an internal
subset of \(C\), transitivity of \(C\) would imply \(C\in_M C\),
contrary to Foundation. Thus all tags and all primitive pairs in this
witness are urelements. Injectivity follows from that of Kuratowski
pairing, and empty pairing follows from the urelement calculation.

For a stratified formula and integer level \(k\), transport each value
at level \(k\) by \(s_k=j^{-k}\). Quantification at that level is
bounded by \(s_k(U)\), sethood is membership in \(s_k(S)\), and pairing
is the same tagged construction with \(s_k(C)\) as marker. A membership
atom with levels \(k,k+1\) satisfies \[
x\in_N a\ \longleftrightarrow\
s_k(x)\in_M s_{k+1}(a)\land s_{k+1}(a)\in_M s_{k+1}(S)
\] since \(s_{k+1}j=s_k\). Equality at the same level is preserved. The
translation uses pure membership formulas with internal parameters for
the transported values and sets. Induction on terms and formulas proves
agreement of evaluations, using bijectivity on the shifted carrier at
quantifiers. Separation on \(s_k(U)\), transport back by \(s_{-k}\), and
the representation of subsets by \(j\) yield the comprehension set for a
variable at level \(k\).

\subsection{The coding relation and representation
axioms}\label{the-coding-relation-and-representation-axioms}

Let \(B_n=(\mathcal P^M)^n(B)\) for external standard \(n\in\mathbb N\).
Put \(D=\bigcup_n B_n^M\) and take \(F(x,y)\) to mean \(x\in D\) and
\(y=\tau(x)\). Each \(B_n\) is an internal member of \(U\) and
\(S^M\subseteq B^M\). For arguments in \(B_n^M\), unordered pairing
costs at most one stage, Kuratowski pairing two stages and \(p_N\) four
stages. Hence \(D\) is closed under tags and primitive pairs, using a
common stage for finitely many arguments. The injectivity and emptiness
of tags, containment of \(S^M\), and closure of \(D\) give F1--F4.

Every internal subset \(X\) of \(U\) with \(X^M\subseteq D\) lies in a
single standard stage in the sense that \(X^M\subseteq B_n^M\) for some
standard \(n\). Otherwise the assertion that some member of \(X\) lies
outside the stage at index \(i\) holds at each standard index. It is an
internal formula since the stage relation is definable by an internal
finite iteration graph. If it failed at every nonstandard index, the
failures would form a nonempty internal set with a least element. This
element is nonstandard, so its predecessor is nonstandard and a smaller
failure. Thus the assertion holds at some nonstandard index. Each
nonstandard natural is above every standard numeral, since the members
of every standard numeral are exactly its standard predecessors.
Monotonicity now contradicts \(X^M\subseteq D\). This is the overspill
argument needed for the construction.

For an object \(A\) let \(X=j^{-1}(A)\). The graph with entries
\(p_N(x,\tau(x))\) for \(x\in_M X\) is an internal subset of \(U\) by
Separation, using the pure membership definitions of the pairs and tags.
Its NFU representative gives exactly LF. For PR take
\(Y=\mathcal P^M(X)\). If \(B_n^M\) bounds \(X^M\), then
\(Y^M\subseteq B_{n+1}^M\). Thus \(E=j(Y)\) is an object. The internal
subset of \(U\) of entries \(p_N(e,a)\) with \(e\in_M Y\), \(a\in_M X\)
and \(a\in_M e\) gives the incidence set under the same representation.
A set-subset \(I\) of \(A\) corresponds to \(j^{-1}(I)\in_M Y\), and
that element is its unique name by internal Extensionality on subsets of
\(X\). This proves the PR support, existence and uniqueness clauses and
completes the model of \(T\).

\section{Categorical enhancements}\label{categorical-enhancements}

\subsection{Points, Boolean subobjects and
splitting}\label{points-boolean-subobjects-and-splitting}

Maps from a terminal singleton correspond to elements of the codomain.
These points distinguish different parallel graphs, which is the
generator property. The subobjects of \(A\) correspond in order to
set-subsets of \(A\), since one inclusion factors through another
exactly when their images are nested. Comprehension gives intersections,
unions and relative complements, so this order is Boolean.

Epimorphisms are precisely the surjective graphs. Surjectivity gives
right cancellation by evaluation. If an image omits an element, the
characteristic map of the image and the constant true map agree on the
image but differ at that element. Thus ambient splitting Choice, the
assertion that every surjective NFU set-function has a set-function
section, implies categorical splitting.

For the converse, any NFU set \(A\) has a singleton image
\(T(A)=\{\{a\}:a\in A\}\) by stratified comprehension. It is an object
because singletons are sets. A surjective \(g:A\to B\) lifts to a
surjection \(T(A)\to T(B)\) via a graph whose edge from \(s\) to \(t\)
asserts that they are singletons of two elements joined by \(g\). Their
underlying elements have a common level, and the singletons and \(g\)
are one level above. A categorical section on the singleton objects can
be lowered to a set graph by the same stratification, now asserting that
the singletons of two input elements form an edge of the section graph.
This gives an ambient section of \(g\).

For the model of §4, consider an ordinary surjective NFU graph
\(g:A\to B\), allowing any ambient sets \(A,B\). Represent the graph and
\(B\) by their exact internal subsets. By Separation the fiber over
\(b\) is the subset of the internal graph extension whose entries are
\(p_N(a,b)\). The test is pure membership with the marker \(C\) as
parameter. Replacement collects the family over the internal extension
of \(B\). Surjectivity makes each fiber nonempty and pair injectivity
makes distinct fibers disjoint. Internal disjoint-family Choice gives an
internal set meeting each fiber in precisely one entry. Its intersection
with the internal graph extension is again an internal subset of \(U\),
hence has an NFU representative. Reversing the selected edges by
stratified comprehension gives the section. This proves ambient
splitting Choice in the same expansion used for PR and the topos.

\subsection{The natural numbers
object}\label{the-natural-numbers-object}

A natural numbers object is an object \(N\) with a point \(z:1\to N\)
and successor \(s:N\to N\) such that any point \(a_0:1\to A\) and
endomorphism \(f:A\to A\) admit a unique map \(r:N\to A\) satisfying
\(rz=a_0\) and \(rs=fr\). We construct it from the axioms of \(T\).

Choose distinct sets \(b,c\). The operation
\(x\mapsto\{p(q,b):q\in x\}\) on \(S_{\rm all}\) has a set graph. Its
input and output sets share a level, with their elements and \(b\) one
lower. Pair injectivity and Extensionality give injectivity, and
\(z=\{p(b,c)\}\) is omitted from the range. Take the subset \(N\) of
\(S_{\rm all}\) belonging to every set-subset containing \(z\) and
closed under this operation. The subset and graph variables sit one
level above the elements. Restriction gives an injective successor \(s\)
on \(N\) with no predecessor of \(z\). A set-subset of \(N\) containing
\(z\) and closed under \(s\) equals \(N\) by its definition.

For \(a_0,f\), form the least set relation \(R\) of pairs from \(N,A\)
containing the pair \(p(z,a_0)\) and closed under
\(p(x,y)\mapsto p(s(x),f(y))\). Comprehension on pair entries tests
membership in every such relation. The edge variables have one level,
and candidate relations and graph parameters one higher. The resulting
relation is closed and contains the base pair. It equals the relation
formed by its base pair and the one-step successors of its own entries.
The latter relation is included in \(R\) and is itself closed since each
of its pairs lies in \(R\). Each pair of \(R\) therefore has this
base-or-successor decomposition.

The fiber at \(z\) contains only \(a_0\) because \(z\) has no
predecessor. A singleton fiber at \(x\) with value \(y\) gives a
singleton fiber at \(s(x)\) with value \(f(y)\) by the decomposition and
injectivity of \(s\). Comprehension forms the subset with singleton
fibers, so induction gives functionality and totality. Any other
recursor agrees at \(z\), and the subset on which its graph and \(R\)
agree is successor-closed. Induction and Extensionality give uniqueness.
Transport through the graph identification yields the categorical
universal property. This proves the natural numbers object in every
model of \(T\). Together with the results on points, subobjects and
sections it proves Theorem 1(3).

\section{The deductive bridge and formal
statements}\label{the-deductive-bridge-and-formal-statements}

The finite signed-tableau calculus uses signed formulas in finite
contexts. A positive sign asserts truth and a negative sign asserts
falsity. There are separate supplies of variable and tableau parameter
names. Refutation closes on a clash of signs, true falsity, a false
equality whose sides are equated by the context, or a contradictory
atomic predicate modulo such equality. Equality is generated by positive
hypotheses, reflexivity, symmetry, transitivity and pair congruence. The
rules include weakening, cut, the signed implication rules,
instantiation of a positive universal at a parameter, a fresh witness
for a negative universal and a fresh parameter naming a term. A theory
is consistent when no finite context consisting of its positively signed
axioms has a refutation.

The ZFC axioms are Extensionality, Empty Set, Pairing, Union, Powerset,
Infinity, Foundation, full Separation and Replacement in pure membership
syntax, and Choice in the form of a choice set for disjoint nonempty
families. The target sentences encode the axioms of §2. Both theories
close their axiom codes by universal quantification over a finite bound
on variable names. In particular, the target schema indexes its
stratifications by finite integer certificates. The adequacy lemmas link
these encodings to their arbitrary-valuation counterparts. Freshening
binders in the schema proof preserves lexical binding and
stratification, including in the presence of parameters.

The completeness proof enumerates ground sentences and extends a
consistent positive theory to a consistent set of signed ground
formulas. At each step cut allows a consistent choice of sign. Fresh
parameter extensions give witnesses for false universals and names for
ground terms. The carrier is the quotient of parameter names by positive
equality, with operations and relations induced by the term names and
positive atoms. Congruence ensures independence of representatives. The
truth lemma follows by induction on formulas, using the fact that every
element is named and the witnesses for negative universals exist.
Consequently tableau consistency of ZFC gives a model of its semantic
axioms. Conversely, soundness follows by induction on a finite
refutation tree: a context all of whose signed assertions hold cannot
have a refutation. Applied to the expansion just constructed, this gives
tableau consistency of \(T\). The same expansion has the categorical
structure proved in §§3 and 5, which establishes Theorem 1(2).

The combined Lean endpoint \texttt{relative\_etcs\_consistency} asserts
that \texttt{ConZFC} implies both \texttt{ConTarget} and
\texttt{HasETCSTargetModel}. The endpoint \texttt{relative\_etcs\_model}
starts directly from a ZFC model. The conditional endpoint
\texttt{etcs\_from\_axioms} supplies the graph identification and the
equivalence of the four additional properties with ambient splitting
Choice. The consistency predicate on the target side is for the original
\(T\). The ETCS corollary reads off the categorical properties of the
same witness supplied by the combined endpoint.

The typed presentation of graph proofs attaches a natural level and a
name to each variable and permits parameters. Its erasure assigns
distinct even names to level--name pairs and disjoint odd names to
finite parameter occurrences. Induction on formulas shows that the
change in valuations commutes with the quantifier updates. Conversely,
on the finite support of a frozen formula, shift all levels of its
integer certificate by one common offset large enough to make them
natural. Interpret each original name at its assigned level in the typed
syntax. Evaluation is preserved for every valuation, including at
quantifiers. This is the reverse coverage endpoint
\texttt{etcs\_schema\_coverage}. Thus the two presentations use the same
stratified comprehension on the same carrier.

\section{Verification evidence}\label{verification-evidence}

The ancillary Lean source {[}3{]} includes a modular entry point,
\texttt{Combined.lean}, a generated counterpart,
\texttt{UnifiedProof.lean}, and separate challenge fixtures. The reports
in {[}4{]} record the following results for the combined proof.

\textbf{Lean kernel checks.} The native build passed using Lean 4.36.0 with
Mathlib pinned at revision
\texttt{fc4f59e577feb1a4956671bc04ac18aaaf8cd842}. The generated
document passed re-elaboration with Lean's trust level set to zero. The
endpoint axiom report and the passing statement comparison record the
permitted metatheoretic axioms \texttt{propext},
\texttt{Classical.choice}, and \texttt{Quot.sound}. The disjoint-family
Choice principle used inside the source model is an axiom of the encoded
ZFC theory.

\textbf{Five locks.} The combined status and individual checker logs
record acceptance by Leanchecker in paranoid mode, Lean4Lean, NanoDa,
Con-leche and Con-ron. For the unified export, Lean4Lean reports 6,903
checked declarations. Con-leche and Con-ron each report acceptance of
6,902 declarations in verified mode. NanoDa reports 7,641 checked
declarations with zero typechecker errors and one diagnostic from its
axiom pretty-printer. The counts are the checkers' own reported totals.
The modular Comparator run checked 14 exact theorem statements and the
allowed axioms. The standard driver encountered a Bubblewrap UID-map
restriction after the native checks. The successful modular run used
paranoid mode with Comparator's nested sandbox disabled inside the
containing workspace sandbox, and returned exit status zero. The
attempted direct comparison of the unified proof with the modular
challenge reported a constant mismatch in the shared bridge body. The
source generation check ties the flattened file to its modular sources.
The unified export has separate direct checker logs, and the passing
exact-statement comparison is the modular run.

\textbf{Seven semantic audits.} The combined review reports all seven as
passing in their documented scopes.

\begin{enumerate}
\def\labelenumi{\arabic{enumi}.}
\tightlist
\item
  \textbf{S1, language and binding.} Pure membership syntax at the
  source, exclusion of \(F\) from comprehension, preservation under
  binder freshening and correct updates in typed erasure.
\item
  \textbf{S2, axiom fidelity.} The frozen NFU and \(F\) fields are used
  on the original carrier. LF retains exact graph support and PR retains
  support and uniqueness. The supplied Lean ETCS source is the audit's
  specification for the ETCS part.
\item
  \textbf{S3, schema coverage.} Full source Separation and Replacement
  and both directions between certified and typed comprehension,
  including the treatment of parameters.
\item
  \textbf{S4, same-model integrity.} One closed-shift witness supplies
  both the NFU expansion and the internal fibers used to derive
  splitting Choice.
\item
  \textbf{S5, categorical fidelity.} Inverse graph translations preserve
  edges, identities and composition. The audit covers the topos
  properties, induction and unique recursion, subobjects and
  complements, the terminal generator and splitting.
\item
  \textbf{S6, frozen dependencies and checks.} Fixture hashes, exact
  modular statements, the permitted axiom set and the kernel checks in
  the recorded execution mode.
\item
  \textbf{S7, syntactic consistency.} The original signed-tableau
  predicates and their adequacy proofs give target consistency from the
  same model used for the categorical enhancements.
\end{enumerate}

The main source locations follow the mathematical dependencies. The
binding, syntax and adequacy proofs use \texttt{Binding.lean},
\texttt{DeductiveEncoding.lean} and the tableau and Henkin modules. The
model construction uses \texttt{ZFCClosedShift.lean},
\texttt{ZFCConcreteShift.lean} and the concrete interpretation and
transfer modules. The finite-limit, exponential and classifier proofs
culminate in \texttt{ToposTheorem.lean}. \texttt{ETCSBridge.lean},
\texttt{ETCSCoverage.lean} and \texttt{ETCSCategory.lean} identify the
typed graph presentation, while \texttt{ETCSChoice.lean} derives
splitting in the constructed model. The combined endpoints assemble
these results in \texttt{Combined.lean}.

An independent replay for this manuscript confirmed the frozen fixture
hashes, the generated-source check, the native modular and unified
builds, the unified trust-zero re-elaboration, and the endpoint axiom
report. The five external checker results and the exact-statement
Comparator result above are from the supplied logs. The seven semantic
audit decisions are those recorded in the supplied review.

The pinned manifest and the scripts named \path{verify-combined.sh}
and \path{check-unified-kernels.sh} in {[}3{]} describe reproduction
of the reported checks. For the supplied \texttt{UnifiedProof.lean}, the
combined status identifies the SHA-256 digest below. The older
partial-development reports in the archive concern earlier source
versions.

\begin{verbatim}
1a8a2c7ab05e60d581a08f2305bead746d40e89abc7fde821a5313738909f44a
\end{verbatim}

\section{Conclusion and discussion}\label{conclusion-and-discussion}

The category constructed from a model of ZFC is a model of ETCS with
Choice that contains the set of all ambient sets as an object. The same
argument gives an ETCS interpretation in every model of the extension
with ambient splitting Choice. The combination of ordinary categorical
operations and this object class is the foundational consequence of the
relative consistency theorem.

The first background document {[}1{]} motivates two ways of treating
subsets. In ambient NFU the set of set-subsets of \(A\) is defined by a
formula with the subset and \(A\) at the same level. The direct
membership relation on pairs of a subset and one of its elements has a
different level constraint. PR supplies names admitting a same-level
incidence graph. The exponential construction uses that graph, and the
diagonal argument uses it to show that no object dominates all objects
by monomorphisms. The universal NFU set itself is outside the
categorical object class. If it were an object, every element of the
entire universe would be in \(D\), and the universal set would represent
\(D\). The set of all ambient sets belongs to the category because F3
supplies codes for all its members. It is also the ambient powerset of
the universal set, since every ambient set is a set-subset of that
universal set.

The importance notes {[}2{]} discuss Cantorian size. A set is Cantorian
if it is equinumerous by a set-function with its singleton image, and
strongly Cantorian if the singleton correspondence itself has a set
graph. The theorem includes \(S_{\rm all}\) in the category directly by
sethood and F3. The cardinal inequalities proposed in the notes are
outside the formal endpoints presented here. Forster, Lewicki and
Vidrine {[}5{]} analyze type raising and related categorical
constructions in stratified set theory, including an elementary topos on
the strongly Cantorian sets. The construction here works on objects
specified by the coding domain, gives ordinary exponentials on those
objects and derives a natural numbers object by the tagging
construction, without a separate Axiom of Counting. Their work on the
stratified Yoneda lemma and small maps addresses further structure
beyond the present universal properties.

Feferman's problem of accommodating large categories {[}6{]} motivates
retaining a universal-set background while supporting ordinary
categorical constructions on a designated collection of sets. The
present theorem establishes this coexistence from the consistency of ZFC
alone. A uniform encoding of arbitrary ambient categories and their
functor categories would require additional results. The discussion of
Muller's foundational criteria in {[}2{]} likewise raises questions
about representing cumulative-hierarchy mathematics and accommodating
structural constructions outside the category studied here. What the
model supplies on its objects is the full finite-limit, power-object and
exponential structure and the four ETCS properties. The optimal
consistency strength of the extension remains open in this treatment.

The checked construction implements the role of the rank cut proposed in
{[}1{]} by taking the external union of standard finite powerset stages
of a closed internal set. It does not require a transitive source model,
and it uses no inaccessible-cardinal assumption. The source model's
nonstandard \(\omega^M\) is used for overspill and boundedness. The
category's natural numbers object comes from a separate internal
least-relation construction in the NFU expansion. Categorical Choice
follows from internal ZFC Choice on the very same witness that
establishes the original topos properties.

\begin{samepage}
\section*{Declaration of AI-assisted
work}\label{declaration-of-ai-assisted-work}
\addcontentsline{toc}{section}{Declaration of AI-assisted work}

OpenAI's ChatGPT (Codex) assisted with manuscript drafting,
reconstruction of the exposition from the supplied Lean sources,
comparison with the verification records, replay of the native Lean
checks and preparation of the PDF, LaTeX and Markdown versions. The
formal results and recorded checks are attributed to the cited Lean
development and verification evidence.

\end{samepage}

\section*{References}\label{references}
\addcontentsline{toc}{section}{References}

\begin{enumerate}
\def\labelenumi{\arabic{enumi}.}
\tightlist
\item
  \emph{NFU Topos}, unpublished background notes.
\item
  \emph{NFU Topos importance}, unpublished discussion notes.
\item
  \emph{NFU F Topos and ETCS Combined Proof}, Lean 4 source.
  Ancillary files accompanying this article, including
  \texttt{Combined.lean} and \texttt{UnifiedProof.lean}.
\item
  \emph{Combined proof verification records}, ancillary files accompanying
  this article under \path{verification/combined}, including the
  status report, independent checker results and semantic audit.
\item
  T. Forster, A. Lewicki and A. Vidrine, \emph{Category theory with
  stratified set theory}, arXiv:1911.04704 (2019),
  \url{https://arxiv.org/abs/1911.04704}.
\item
  S. Feferman, \emph{Foundations of unlimited category theory: What
  remains to be done}, Review of Symbolic Logic \textbf{6} (2013),
  6--15, \url{https://doi.org/10.1017/S1755020312000111}.
\item
  R. B. Jensen, \emph{On the consistency of a slight (?) modification of
  Quine's New Foundations}, Synthese \textbf{19} (1969), 250--263.
\item
  F. W. Lawvere, \emph{An elementary theory of the category of sets},
  Proceedings of the National Academy of Sciences \textbf{52} (1964),
  1506--1511, \url{https://doi.org/10.1073/pnas.52.6.1506}.
\end{enumerate}

\end{document}